\documentclass[11pt]{article}
\usepackage[matrix,arrow,curve,cmtip]{xy}
\usepackage{graphicx}
\usepackage{amssymb}
\usepackage{amsmath}
\usepackage{latexsym}
\usepackage{eucal}
\usepackage{theorem}
\usepackage[a4paper,width=170mm,height=230mm]{geometry}
\usepackage{enumitem}
\usepackage{tikz-cd}
\usepackage{titlesec}
\titleformat{\section}[hang]%
{\bf\filcenter\large}{\thesection.}{1ex}{}%
\titleformat{\subsection}[runin]%
{\bfseries\normalsize}{}{0ex}{}
\titleformat{\paragraph}[runin]%
{\bfseries\normalsize}{}{0ex}{}[.]

\usepackage[bottom]{footmisc}

\def\to{\mbox{$\xymatrix@1@C=5mm{\ar@{->}[r]&}$}}
\def\tto{\mbox{$\xymatrix@1@C=5mm{\ar@{=>}[r]&}$}}
\def\biar{\mbox{$\xymatrix@1@C=5mm{\ar@<1.5mm>[r]\ar@<-0.5mm>[r]&}$}}
\def\adjar{\mbox{$\xymatrix@1@C=5mm{\ar@<1.5mm>@{<-}[r]\ar@<-0.5mm>[r]&}$}}
\def\adjdist{\mbox{$\xymatrix@1@C=5mm{\ar@<1.5mm>@{<-}[r]|{\distsign}\ar@<-0.5mm>[r]|{\distsign}&}$}}
\def\adjmat{\mbox{$\xymatrix@1@C=5mm{\ar@<1.5mm>@{<-}[r]|{\matsign}\ar@<-0.5mm>[r]|{\matsign}&}$}}
\def\iso{\mbox{$\xymatrix@1@C=6mm{\ar@{->}[r]^{\sim}&}$}}
\def\distsign{\begin{picture}(0,0)\put(0,0){\circle{4}}\end{picture}}
\def\dist{\mbox{$\xymatrix@1@C=5mm{\ar@{->}[r]|{\distsign}&}$}}
\def\matsign{\begin{picture}(0,0)\put(0,-2){\line(0,1){4}}\end{picture}}
\def\mat{\mbox{$\xymatrix@1@C=5mm{\ar@{->}[r]|{\matsign}&}$}}
\newcommand\inlineto[1]{\mbox{$\xymatrix@1@C=5mm{\ar@{->}[r]|{{#1}}&}$}} % for A-f->B

\usepackage{xcolor}
\usepackage{hyperref}
\hypersetup{
  colorlinks=true,
  linkcolor=blue!70!black,   % Internal links (theorems, sections, equations)
  citecolor=blue!70!black,   % Bibliography citations
  urlcolor=blue!70!black     % External URLs
}
\usepackage{zref-clever}

\newtheorem{theorem}{Theorem}[section]
\newtheorem{lemma}[theorem]{Lemma}

\newtheorem{proposition}[theorem]{Proposition}
\newtheorem{corollary}[theorem]{Corollary}
{\theorembodyfont{\upshape}\newtheorem{example}[theorem]{Example}}
{\theorembodyfont{\upshape}\newtheorem{summary}[theorem]{Summary}}

\renewenvironment{proof}[1][Proof.]{\begin{trivlist}\item[\hskip\labelsep\emph{#1}]}{\hfill$\Box$\end{trivlist}}

\zcsetup{cap=true} % capitalize : "Theorem" etc.
\AddToHook{env/lemma/begin}{\zcsetup{countertype={theorem=lemma}}}
\AddToHook{env/definition/begin}{\zcsetup{countertype={theorem=definition}}}
\AddToHook{env/proposition/begin}{\zcsetup{countertype={theorem=proposition}}}
\AddToHook{env/corollary/begin}{\zcsetup{countertype={theorem=corollary}}}
\AddToHook{env/example/begin}{\zcsetup{countertype={theorem=example}}}
\AddToHook{env/summary/begin}{\zcsetup{countertype={theorem=summary}}}

\def\Rel{\mathsf{Rel}}

\def\:{\colon}
\def\1{\mathbf{1}}
\def\2{\mathbf{2}}
\def\Dist{{\sf Dist}}
\def\Matr{{\sf Matr}}
\def\Mnd{{\sf Bim}}
\def\Cat{{\sf Cat}}

\def\Map{{\sf Map}}
\def\Q{\mathcal{Q}}
\def\C{\mathcal{C}}

\def\P{\mathcal{P}}
\def\bbA{\mathbb{A}}
\def\bbB{\mathbb{B}}

\def\bbX{\mathbb{X}}
\def\Z{\mathbb{Z}}
\def\eqref#1{(\ref{#1})}
\def\inv{^{-1}}
\def\o{^{\circ}}
\def\cc{_\mathsf{cc}}
\def\s{_\mathsf{s}}
\def\sc{_\mathsf{sc}}
\def\sym{_{\mathsf{sym}}}
\def\id{\mathsf{id}}
\def\sw{\mathsf{sw}}
\def\si{_\mathsf{si}}

\def\Idl{\mathsf{Idl}}
\def\op{^\mathsf{op}}
\def\Bim{\mathsf{Bim}}
\renewcommand\searrow{\backslash}
\renewcommand\swarrow{/}
\def\lr{\searrow} % left residual
\def\rr{\swarrow} % right residual
\renewcommand{\1}{\text{\usefont{U}{bbold}{m}{n}1}} % does it compile on arXiv?
\newcommand\matr[1]{\begin{pmatrix}#1\end{pmatrix}}

\title{On symmetric adjoint distributors, \\ Cauchy-bilateral quantaloids, \\ and a distributive law}
\author{Isar Stubbe}
\date{December 1, 2026}

\begin{document}

\maketitle

\begin{quote}{\small
{\bf Abstract.} 
Given an involutive quantaloid $\Q$, we study adjoint bimodules between monads in $\Q$, and in particular symmetric adjoints between symmetric monads (i.e.\ adjoint = involute). To do so, we introduce `universal (symmetric) monads' and `universal (symmetric) adjoints', and formulate an exact condition on $\Q$ to express that any adjunction between symmetric monads is symmetric. For small $\Q$, we apply this to bimodules in the matrix quantaloid over $\Q$, which is precisely the quantaloid of $\Q$-enriched categories and distributors: thus we give an elementary condition on $\Q$ (that we call `weakly Cauchy-bilateral') that expresses precisely when every left adjoint distributor between symmetric $\Q$-categories is adjoint to its involute. Since this problem is equivalent to asking for every Cauchy completion of a symmetric $\Q$-category to be symmetric, we recover (up to a slight reformulation) a result by Gutiérrez García and Höhle (2025). On the other hand, we show that our condition is strictly weaker than the `Cauchy-bilaterality' of Heymans and Stubbe (2011). In the spirit of the latter reference, we show that weak Cauchy-bilaterality is equivalent to the existence of a distributive law of Cauchy completion over symmetrization (on the category of $\Q$-categories), and that Cauchy-bilaterality holds precisely when this distributive law is invertible.
% 06F07 	Quantales
% 18B35  	Preorders, orders, domains and lattices (viewed as categories)
% 18D20  	Enriched categories (over closed or monoidal categories)
% 18N10  	2-categories, bicategories, double categories
}\end{quote}

\section{Introduction}

In the quantaloid $\Rel$ of sets and relations, it is a simple fact that every left adjoint morphism is left adjoint to its opposite. Reckoning that ``taking the opposite relation'' is an involution on $\Rel$, this means that every adjunction is symmetric for that involution. This is a very strong property, and is certainly not true in every involutive quantaloid---so it merits further investigation. Thinking of a relation between two sets as a boolean matrix, it is quickly clear that $\Rel$ is exactly $\Matr(\2)$; it is the direct-sum-completion of the 2-element boolean algebra. This suggests that the property of having all adjoints to be symmetric in $\Rel=\Matr(\2)$ may very well depend on specific properties of $\2$, and how these propagate through the universal construction $\2\mapsto\Matr(\2)$. More generally, thus, it is interesting to know when, for a given involutive quantaloid $\Q$, all adjoints in $\Matr(\Q)$ are symmetric. 

But we wish to take this one step further. Consider the quantaloid $\Idl$, which has preordered sets as objects and so-called ideal relations as morphisms: an ideal relation $R\:(A,\leq_A)\to(B,\leq_B)$ is a relation $R\subseteq B\times A$ such that $b'\leq_B b~R~a\leq_A a'$ implies $b'~R~a'$ for all $a,a'\in A$ and $b,b'\in B$. Taking the opposite of an ideal relation is an ideal relation between the opposite orders, $R\op\:(B,\leq_B\op)\to(A,\leq_A\op)$, so ``taking opposites'' is no longer an involution on $\Idl$. However, restricting to the symmetric objects of $\Idl$, namely those orders which are equal to their opposite (i.e.\ equivalence relations), it is again true that in $\Idl\sym\simeq\Rel$ all adjoints are symmetric. Now, it is easily understood that $\Idl$ is precisely obtained by splitting monads in $\Rel$, that is, $\Idl=\Bim(\Matr(\2))$. More generally, this double universal construction -- taking matrices, splitting monads -- makes sense for any (small) quantaloid $\Q$ instead of $\2$, and produces precisely the quantaloid $\Dist(\Q)=\Bim(\Matr(\Q))$ of $\Q$-enriched categories and distributors. Given an involutive quantaloid $\Q$, we are thus interested in the symmetry of adjoints in $\Dist\sym(\Q)$, the full subquantaloid of symmetric $\Q$-categories. This problem was already raised by Betti and Walters \cite{BW82}, in a slightly different guise: given an involutive quantaloid $\Q$, when is the Cauchy completion of every symmetric $\Q$-enriched category again symmetric? Indeed, as explained in \zcref{P1} below, this is equivalent to the symmetry of every adjoint in $\Dist\sym(\Q)$.

In this paper, we study the symmetry of adjoints in $\Dist\sym(\Q)$ by explicitly considering the two steps $\Q\mapsto\Matr(\Q)$ and $\Matr(\Q)\mapsto\Bim\sym(\Matr(\Q))$ separately. For the study of (symmetric) adjoint bimodules specifically, we employ the following idea (\zcref{L10,L11}): any pair of morphisms $f\:A\to B$ and $g\:B\to A$ in $\Q$ determines a \emph{universal monad} $t=f\rr f\wedge g\lr g$, resp.\ a \emph{universal symmetric monad} $s=t\wedge t\o$, for which $f$ and $g$ underlie a pair of bimodules between $(A,1_A)$ and $(B,t)$, resp.\ between $(A,1_A)$ and $(B,s)$. Applying this trick to adjoint pairs of bimodules (\zcref{L1}), the symmetry of all adjoints in $\Bim\sym(\Q)$ reduces to the symmetry of those adjoints whose domain is an identity monad and whose codomain is a universal symmetric monad (\zcref{P2}). This leads to an easy elementary characterization of those involutive quantaloids $\Q$ for which all adjoints in $\Bim\sym(\Q)$ are symmetric (\zcref{T1}). Replacing $\Q$ by $\Matr(\Q)$, and using that matrices are (essentially) families of morphisms in $\Q$, we then find an elementary characterization of those involutive quantaloids $\Q$ for which all adjoints in $\Dist\sym(\Q)$ are symmetric (\zcref{P3}); we shall call these \emph{weakly Cauchy-bilateral}.
That last result is (almost) identical to a result obtained by Gutiérrez García and Höhle \cite{GGH25}, and also their proof can be considered a forerunner of the argument that we give here: they make a single computation of what turns out to be (as we call it here) the universal symmetric $\Q$-category (= universal symmetric monad in $\Matr(\Q)$). At the very least, here we hope to add insight into that computation by giving a structural analysis that provides almost trivial arguments, once the right definitions are put in place. 

On the other hand, in a previous paper by Heymans and Stubbe \cite{HS11}, one finds sufficient conditions on an involutive quantaloid $\Q$ for the existence of a (necessarily unique) distributive law of the Cauchy completion monad over the symmetrization comonad on the category $\Cat(\Q)$ of $\Q$-categories and functors; the quantaloids satisfying those sufficient conditions were called \emph{Cauchy-bilateral} in \cite{HS11}. As a consequence, the Cauchy completion (co)restricts to $\Cat\sym(\Q)$, meaning that the Cauchy completion of any symmetric $\Q$-category is again symmetric; and -- as we saw -- this is equivalent to saying that all adjoints in $\Dist\sym(\Q)$ are symmetric. It is easily seen that the conditions of \cite{HS11} imply those that we give in \zcref{P3} (which explains our choice of terminology); therefore, the many (important) examples from \cite{HS11} also satisfy the conditions we give here. But here too we can trace this relation back to a simple phenomenon involving (symmetric) adjoint bimodules: it amounts to the criterion that any adjoint pair in $\Bim(\Q)$ whose domain is an identity monad and whose codomain is a universal monad, determines a symmetric adjoint pair in $\Bim\sym(\Q)$ between that identity monad and a universal symmetric monad (\zcref{L20}). We can thus phrase the crux of Heymans and Stubbe's argument for $\Bim(\Q)$ first (\zcref{T10}), and its application to $\Matr(\Q)$ then leads to (a slight rephrasing of) the result cited from \cite{HS11} in \zcref{T30}. Once this is in place, we reuse some of the arguments already present in \cite{HS11} to show that weak Cauchy-bilaterality is equivalent to the \emph{existence} of a distributive law of Cauchy completion over symmetrization (on the category of $\Q$-categories), whereas Cauchy-bilaterality holds precisely when this distributive law is \emph{invertible}; see \zcref{TX}.

In a final section, we recall some known examples, and give two new ones too: they serve to show that the implications between the properties of involutive quantaloids mentioned above (and other related properties) are strict. We end with a schematic presentation of all notions and their strict implications encountered in this paper.

We used \emph{Anthropic's Claude Opus 5.5} to find \zcref{E4} and to proofread the draft and check the mathematics. Other than that, this paper was entirely written by the author---who therefore claims all mistakes as his own!

\section{Precise statement of the problem}\label{S1}

Throughout we consider an involutive quantaloid $\Q$; the involution will be denoted as $f\mapsto f\o$. An endomorphism $t\:A\to A$ in $\Q$ is symmetric when $t=t\o$; an adjunction $f\dashv f^*$ is symmetric when $f^*=f\o$. The residuals in $\Q$ (read as ``under'' and ``over'') will be denoted as follows:
\[g\circ f\leq h\iff f\leq g\searrow h\iff g\leq h\swarrow f.\]
The involution on $\Q$ carries over straightforwardly to the quantaloid $\Matr(\Q)$ of $\Q$-matrices\footnote{Whenever we perform this construction, we shall tacitly suppose that $\Q$ is small. The objects of $\Matr(\Q)$ are $\Q$-typed (small) sets, which we shall typically write as $t\:A\to\Q_0$, and a morphism $M\:A\mat B$ is a matrix $(M(b,a)\:ta\to tb)_{(a,b)}$ of $\Q$-arrows indexed by elements of $A\times B$. Mind the contravariancy: it fits with the usual formula for matrix multiplication, which provides the composition in $\Matr(\Q)$. Identities are obvious, and the supremum of parallel matrices is computed elementwise ``as in $\Q$''. The full embedding $\Q\to\Matr(\Q)$, that maps a morphism $f\:X\to Y$ to the one-element matrix $(f)\:\{*\}_X\mat\{*\}_Y$ (where it is understood that $\{*\}_X$ is the singleton of type $X$), is the direct-sum completion of $\Q$.}: for a matrix $M\:A\mat B$, one puts $M\o\:B\mat A$ to have elements $M\o(a,b)=M(b,a)\o$ (for all $a\in A$ and $b\in B$). Similarly, the involution on $\Q$ carries over to the quantaloid $\Mnd\sym(\Q)$ of symmetric monads and bimodules\footnote{A monad $(A,m)$ in $\Q$ is a morphism $m\:A\to A$ such that $m\circ m=m\geq 1_A$, and it is symmetric when $m\o=m$. A bimodule $f\:(A,m)\dist(B,n)$ between monads is a morphism $f\:A\to B$ such that $f\circ m\leq f\geq n\circ f$. The composition of sequential bimodules and the supremum of parallel bimodules is computed ``as in $\Q$''; but the identity bimodule on $(A,t)$ is $t$. The full embedding $\Q\mapsto\Bim(\Q)$, which sends a morphism $f\:A\to B$ to the bimodule $f\:(A,1_A)\dist(B,1_B)$, is the split-monad completion of $\Q$; and its corestriction to $\Bim\sym(\Q)$ is the split-symmetric-monad completion.} in $\Q$: for a bimodule $f\:(A,m)\dist(B,n)$ between monads in $\Q$, also $f\o\:(B,n\o)\dist(A,m\o)$ is a bimodule, and this produces an involution when restricted to symmetric monads.

The objects and morphisms of $\Dist(\Q)=\Mnd(\Matr(\Q))$, resp.\ $\Dist\sym(\Q)=\Mnd\sym(\Matr(\Q))$, are $\Q$-categories and $\Q$-distributors, resp.\ symmetric $\Q$-categories and distributors. Explicitly, a $\Q$-category $\bbA$ is a $\Q$-typed set of objects, $t\:\bbA_0\to\Q_0$, together with a hom-matrix $(\bbA(y,x)\:tx\to ty)_{(x,y)}$ that satisfies the composition and identity inequalities: $\bbA(z,y)\circ\bbA(y,x)\leq\bbA(z,x)$ and $1_{tx}\leq\bbA(x,x)$ for all $x,y,z\in\bbA_0$. Such a $\Q$-category is symmetric when moreover $\bbA(y,x)=\bbA(x,y)\o$ for every hom-arrow. Similarly, a distributor $\Phi\:\bbA\dist\bbB$ is a matrix $\Phi\:\bbA_0\mat\bbB_0$ such that $\Phi(y,x')\circ\bbA(x',x)\leq\Phi(y,x)\geq\bbB(y,y')\circ\Phi(y',x)$ for all $x,x'\in\bbA_0$ and $y,y'\in\bbB_0$. For general $\Q$-category theory (and several historical references), we refer to \cite{S05}; we shall here only recall those notions that are directly relevant for this paper.

For any object $X\in\Q$, we write $\1_X$ for the $\Q$-category with the singleton object-set $\{*\}_X$ (the single element $*$ is of type $X$) and whose single hom-arrow is $1_X$. Given a (not necessarily symmetric) $\Q$-category $\bbA$, a distributor $\phi\:\1_X\dist\bbA$ is called a \emph{(contravariant) presheaf} on $\bbA$ of type $X$, and it is a \emph{Cauchy presheaf} when it has a right adjoint, then denoted typically as $\phi^*\:\bbA\dist\1_X$. The collection of all presheaves on $\bbA$ forms a $\Q$-category $\P\bbA$, whose hom-arrows are computed by residuals in the quantaloid $\Dist(\Q)$ (which are the same as in $\Matr(\Q)$):
\[\mbox{for }
\begin{array}{c}\xymatrix@C=2ex{
\1_X\ar@{-->}[rr]|{\distsign}^{\psi\lr\phi} \ar[dr]|{\distsign}_{\phi} &\ar@{}[d]|(0.35){\geq}& \1_Y\ar[dl]|{\distsign}^{\psi} \\
& \bbA}
\end{array}
\mbox{ we put }\P(\bbA)(\psi,\phi)=\bigwedge_{a\in\bbA_0}\psi(a)\lr\phi(a):X\to Y.\]
(That is, $\P\bbA(\psi,\phi)$ is the single element of the residual $\psi\lr\phi$.) The full subcategory of Cauchy presheaves is denoted $\bbA\cc\subseteq\P\bbA$; it is called the \emph{Cauchy completion} of $\bbA$. By general computations with adjoints in any quantaloid, we have that $\bbA\cc(\psi,\phi)=\psi^*\circ\phi$ for any two Cauchy presheaves $\phi\:\1_X\dist\bbA$ and $\psi\:\1_Y\dist\bbA$. 

Given any $\Q$-category $\bbA$, its Cauchy completion $\bbA\cc$ is a symmetric $\Q$-category if and only if, for any pair of Cauchy presheaves on $\bbA$, say
\[\begin{tikzcd}
\1_X\ar[r,"\phi","\circ" marking,yshift=1.2ex]\ar[r,phantom,labels={font=\tiny},"\perp"] & \bbA\ar[l,"\phi^*","\circ" marking,yshift=-1.2ex]
\end{tikzcd}
\qquad\mbox{ and }\qquad\
\begin{tikzcd}
\1_Y\ar[r,"\psi","\circ" marking,yshift=1.2ex]\ar[r,phantom,labels={font=\tiny},"\perp"] & \bbA\ar[l,"\psi^*","\circ" marking,yshift=-1.2ex]
\end{tikzcd},\]
we have $\psi^*\circ\phi=(\phi^*\circ\psi)\o$ (because this says exactly that $\bbA\cc(\psi,\phi)=\bbA\cc(\phi,\psi)\o$). Let $a\in\bbA$ and put the so-called representable Cauchy presheaf 
\[\begin{tikzcd}
\1_{ta}\ar[r,"{\bbA(-,a)}","\circ" marking,yshift=1.2ex]\ar[r,phantom,labels={font=\tiny},"\perp"] & \bbA\ar[l,"{\bbA(a,-)}","\circ" marking,yshift=-1.2ex]\end{tikzcd}\]
in place of $\psi\dashv\psi^*$, then (by the Yoneda Lemma\footnote{Our reference for general $\Q$-enriched category theory is \cite{S05}. For this paper, it is enough to understand that, for any $a\in\bbA_0$, the composite of the (left adjoint) representable distributor $\bbA(-,a)\:\1_{ta}\dist\bbA$ with any other distributor $\Phi\:\bbA\dist\bbB$ is precisely $\Phi(-,a)\:\1_{ta}\dist\bbB$; and similarly, for any $b\in\bbB_0$, the composite of $\Phi\:\bbA\dist\bbB$ with the (right adjoint) representable distributor $\bbB(b,-)\:\bbB\dist\1_{tb}$ is exactly $\Phi(b,-)\:\bbA\dist\1_{tb}$.}) the above implies that $\phi(a)=(\phi^*(a))\o$, i.e.\ $\phi^*=\phi\o$ for every Cauchy presheaf into $\bbA$. In words: if the Cauchy completion $\bbA\cc$ is a symmetric $\Q$-category, then any Cauchy presheaf into $\bbA$ is symmetric. The converse also holds: because for $\phi\dashv\phi\o$ and $\psi\dashv\psi\o$ we do have $\bbA\cc(\psi,\phi)=\psi\o\circ\phi=(\phi\o\circ\psi)\o=\bbA\cc(\phi,\psi)\o$. Note, by the way, that (by consideration of the representable Cauchy presheaves) the symmetry of $\bbA\cc$ obviously requires that of $\bbA$ too. Moreover, any adjoint pair
\[\begin{tikzcd}
\bbX\ar[r,"\Phi","\circ" marking,yshift=1.2ex]\ar[r,phantom,labels={font=\tiny},"\perp"] & \bbA\ar[l,"\Phi^*","\circ" marking,yshift=-1.2ex]
\end{tikzcd}\]
determines\footnote{The converse holds too; see \zcref{L-4}.} (by precomposition with representables), for every $x\in\bbX$, a Cauchy presheaf
\[\begin{tikzcd}
\1_{tx}\ar[r,"{\Phi(-,x)}","\circ" marking,yshift=1.2ex]\ar[r,phantom,labels={font=\tiny},"\perp"] & \bbA\ar[l,"{\Phi^*(x,-)}","\circ" marking,yshift=-1.2ex]
\end{tikzcd}\]
and clearly $\Phi^*=\Phi\o$ if and only if each of these Cauchy presheaves is left adjoint to its involute. Therefore we get:
\begin{lemma}\label{L0}
Let $\Q$ be an involutive quantaloid. For any $\Q$-category $\bbA$, the following are equivalent:
\begin{enumerate}
\item the Cauchy completion $\bbA\cc$ is a symmetric $\Q$-category,
\item all Cauchy presheaves on $\bbA$ are symmetric,
\item for any symmetric $\Q$-category $\bbX$, all left adjoints $\Phi\:\bbX\dist\bbA$ are symmetric,
\item for any $\Q$-category $\bbX$, all left adjoints $\Phi\:\bbX\dist\bbA$ are symmetric.
\end{enumerate}
In case these (equivalent) conditions hold, $\bbA$ is necessarily a symmetric $\Q$-category.
\end{lemma}
Letting the (symmetric) $\bbA$ vary in the above, we can thus record:
\begin{theorem}\label{P1}
Let $\Q$ be an involutive quantaloid. The following are equivalent:
\begin{enumerate}
\item the Cauchy completion of any symmetric $\Q$-category is again symmetric,
\item all adjoints in $\Dist\sym(\Q)$ are symmetric.
\end{enumerate}
\end{theorem}
Because the base quantaloid $\Q$ is a full subquantaloid of $\Dist\sym(\Q)$, we can add:
\begin{corollary}\label{C0}
In an involutive quantaloid $\Q$ satisfying the equivalent conditions of \zcref{P1}, all left adjoints are symmetric (but the converse is not true: see the examples in \zcref{S:Ex}).
\end{corollary}

With \zcref{P1}, the problem that we wish to address can now be stated as: find elementary\footnote{``Elementary'' is meant to refer to a statement in terms of the given quantaloid $\Q$---its morphisms and their composition, suprema and/or involutes.} necessary-and-sufficient conditions on an involutive quantaloid $\Q$ for all adjoints in $\Dist\sym(\Q)$ to be symmetric. We shall study the symmetry of adjoints in $\Dist\sym(\Q)=\Mnd\sym(\Matr(\Q))$ by breaking the problem down: we study symmetric adjoints in $\Mnd\sym(\Q)$ first, and then replace $\Q$ by $\Matr(\Q)$.

\section{The case of bimodules}\label{S3}

We begin with a simple fact on adjoint bimodules:
\begin{lemma}\label{L-10}
Let $\Q$ be any quantaloid. For a bimodule $f\:(A,m)\dist(B,n)$ in $\Bim(\Q)$, the following are equivalent:
\begin{enumerate}
\item $f\:(A,m)\dist(B,n)$ is a left adjoint,
\item $f\:(A,1_A)\dist(B,n)$ is a left adjoint.
\end{enumerate}
Moreover, both right adjoints have the same underlying morphism in $\Q$.
\end{lemma}
\begin{proof}
Suppose (1) and write $g\:(B,n)\dist(A,m)$ for the right adjoint to $f\:(A,m)\dist(B,n)$, then composing with the adjunction $m\dashv m\:(A,1_A)\adjdist(A,m)$ gives the adjunction in (2). 

Conversely, suppose that $g\:(B,n)\dist(A,1_A)$ is right adjoint to $f\:(A,1_A)\dist(B,n)$. Then $mg=1_Amg\leq gfmg\leq gfg\leq gn\leq g$ so the morphism $g$ also underlies a bimodule $g:(B,n)\dist(A,m)$. Moreover, $m=m1_A\leq mgf\leq gf$, and the counit carries over unchanged, so the adjunction in (1) is proved.
\end{proof}
The above says that, to check left adjointness of a bimodule, it suffices to do so with the identity monad on the domain. But we cannot ``trivialize'' the codomain monad too---for that would make adjointness in $\Bim(\Q)$ equivalent to adjointness (of the underlying morphisms) in $\Q$, which is not the case. However, for adjunctions in $\Bim(\Q)$, we can replace the codomain monad by a ``best possible choice'', that we introduce in the following.
\begin{lemma}\label{L10}
Given any two morphisms $f\:A\to B$ and $g\:B\to A$ in $\Q$, putting 
\[t=(f\swarrow f)\wedge(g\searrow g)\] 
gives the largest monad on $B$ making both $f$ and $g$ bimodules from the identity monad on $A$:\[\begin{tikzcd}
(A,1_A)\ar[r,"f","\circ" marking,yshift=1ex]& (B,t)\ar[l,"g","\circ" marking,yshift=-1ex]
\end{tikzcd}\]
We shall say that $t$ is the \emph{universal monad} determined by $f$ and $g$. 
\end{lemma}
\begin{proof}
The unit inequality $1_B\leq t$ is equivalent to $1_B\leq f\swarrow f$ and $1_B\leq g\searrow g$, which are in turn equivalent to the trivial inequalities $f\leq f$ and $g\leq g$; as for the multiplication, we can compute that 
$t t=((f\swarrow f)\wedge(g\searrow g))((f\swarrow f)\wedge(g\searrow g))\leq((f\swarrow f)(f\swarrow f))\wedge((g\searrow g)(g\searrow g))\leq(f\swarrow f)\wedge(g\searrow g)=t$. That $f$ and $g$ are bimodules follows from $tf=((f\swarrow f)\wedge(g\searrow g))f\leq(f\swarrow f)f\leq f$ and similarly $gt\leq g$. Finally, if $n\:B\to B$ is a monad such that $nf\leq f$ and $gn\leq g$, then also $n\leq f\swarrow f$ and $n\leq g\searrow g$, so $n\leq t$.
\end{proof}
The monad $t$ need not be symmetric, but (as for any monad) putting $s=t\wedge t\o$ defines a symmetric monad. In fact:
\begin{lemma}\label{L11}
Given any two morphisms $f\:A\to B$ and $g\:B\to A$ in $\Q$, putting 
\[s=(f\rr f)\wedge(g\lr g)\wedge(f\rr f)\o\wedge(g\lr g)\o\] 
gives the largest symmetric monad on $B$ making $f$ and $g$ bimodules from the identity monad on $A$:
\[\begin{tikzcd}
(A,1_A)\ar[r,"f","\circ" marking,yshift=1ex]& (B,s)\ar[l,"g","\circ" marking,yshift=-1ex]
\end{tikzcd}\]
We shall say that $s$ is the \emph{universal symmetric monad} determined by $f$ and $g$. 
\end{lemma}
\begin{proof}
The computations are similar to those above.
\end{proof}
For these constructions, $f$ need not be adjoint to $g$ (nor related in any other way); the monads $t$ and $s$ depend on both $f$ and $g$. But when we start from an adjunction in $\Bim(\Q)$, we can say more:
\begin{proposition}\label{L1}
Let $\Q$ be an involutive quantaloid. Any adjoint pair
\[\begin{tikzcd}
(A,m)\ar[r,"f","\circ" marking,yshift=1ex]\ar[r,phantom,labels={font=\tiny},"\perp"] & (B,n)\ar[l,"f^*","\circ" marking,yshift=-1ex]
\end{tikzcd}\]
in $\Mnd(\Q)$ determines the adjoint pair
\[\begin{tikzcd}
(A,1_A)\ar[r,"f","\circ" marking,yshift=1ex]\ar[r,phantom,labels={font=\tiny},"\perp"] & (B,t_f)\ar[l,"f^*","\circ" marking,yshift=-1ex]
\end{tikzcd}\]
where $t_f=(f\swarrow f)\wedge(f^*\searrow f^*)$ is the universal monad determined by $f$ and $f^*$; and if moreover $n=n\o$ (so the given monad on $B$ is symmetric), then it furthermore determines the adjoint pair
\[\begin{tikzcd}
(A,1_A)\ar[r,"f","\circ" marking,yshift=1ex]\ar[r,phantom,labels={font=\tiny},"\perp"] & (B,s_f)\ar[l,"f^*","\circ" marking,yshift=-1ex]
\end{tikzcd}\]
where $s_f=t_f\wedge t_f\o$ is the universal symmetric monad determined by $f$ and $f^*$. Therefore, we have $f^*=f\o$ in either of these adjunctions if and only if it holds in all of them (where for the third adjunction we must assume symmetry of $n$).
\end{proposition}
\begin{proof}
The unit of the given adjunction implies that $f^*f\geq m\geq 1_A$; and from the inequalities $nf\leq f$ and $f^*n\leq f^*$ we get with the counit that $ff^*\leq n\leq f\rr f\wedge f^*\lr f^*=t_f$. When $n=n\o$ we get moreover that $ff^*\leq n\wedge n\o\leq t_f\wedge t_f\o=s_f$.
\end{proof}
Given a left adjoint $f\:(A,m)\dist(B,n)$ in $\Bim(\Q)$, we shall refer to both $f\:(A,1_A)\dist(B,t_f)$ and $f\:(A,1_A)\dist(B,s_f)$ (in case $n=n\o$) as the associated \emph{universal left adjoints}. It follows that:
\begin{proposition}\label{P2}
Let $\Q$ be an involutive quantaloid. For any two objects $A$ and $B$ in $\Q$, the following are equivalent:
\begin{enumerate}
\item all left adjoints $f\:(A,m)\dist(B,n)$ in $\Mnd\sym(\Q)$ are symmetric,
\item all universal left adjoints $f\:(A,1_A)\dist(B,s_f)$ in $\Mnd\sym(\Q)$ are symmetric,
\item for any two morphisms $f\:A\to B$ and $g\:B\to A$ in $\Q$,
\begin{equation*}
\left.\begin{array}{l}
1_A\leq gf\\
fgf\leq f\\
gfg\leq g\\
f\o fg\leq f\o\\
fgg\o\leq g\o\end{array}\right\}\Longrightarrow f=g\o.
\end{equation*}
\end{enumerate}
\end{proposition}
\begin{proof}
(1$\Leftrightarrow$2) holds by \zcref{L1}. The third statement is the explicit expression of (2): it exactly states what it means for two morphisms $f$ and $g$ to form a universal adjunction from $(A,1_A)$ to $(B,s)$ with $s=(f\swarrow f)\wedge(g\searrow g)\wedge(f\swarrow f)\o\wedge(g\searrow g)\o$: $1_A\leq gf$ is the unit of the adjunction and its counit $fg\leq s$ is easily seen to be equivalent to the four other inequalities; finally, $f=g\o$ is the statement that this adjunction is symmetric.
\end{proof}
By letting the objects $A$ and $B$ vary over all objects of $\Q$ in the above, we find:
\begin{theorem}\label{T1}
Let $\Q$ be an involutive quantaloid. The following are equivalent:
\begin{enumerate}
\item all left adjoints in $\Mnd\sym(\Q)$ are symmetric,
\item for any $f\:A\to B$ and $g\:B\to A$ in $\Q$,
\begin{equation*}
\left.\begin{array}{l}
1_A\leq gf\\
fgf\leq f\\
gfg\leq g\\
f\o fg\leq f\o\\
fgg\o\leq g\o\end{array}\right\}\Longrightarrow f=g\o.
\end{equation*}
\end{enumerate}
\end{theorem}
We thus have an elementary property of $\Q$ that characterizes the symmetry of all adjoints in $\Mnd\sym(\Q)$. 

\section{The case of distributors}

Applying the results from \zcref{S3} to the quantaloid $\Matr(\Q)$, we find an elementary expression for the symmetry of all adjoints in $\Dist\sym(\Q)=\Bim\sym(\Matr(\Q))$.
\begin{theorem}\label{P3}
For any small involutive quantaloid $\Q$, the following are equivalent:
\begin{enumerate}
\item all left adjoints in $\Dist\sym(\Q)$ are symmetric,
\item for any object $X$ in $\Q$ and any symmetric $\Q$-category $\bbA$, all left adjoint distributors $\phi\:\1_X\dist\bbA$ are symmetric,
\item for any singleton $\Q$-set $\{x\}$, any $\Q$-set $A$, and any $\Q$-matrices $M\:\{x\}\mat A$ and $N\:A\mat\{x\}$, 
\[\left.\begin{array}{l}
1_{tx}\leq NM \\
MNM\leq M \\
NMN\leq N \\
M\o MN\leq M\o \\
MNN\o\leq N\o
\end{array}\right\}\Longrightarrow M=N\o,\]
\item for any family $(f_i\:X\to Y_i,g_i\:Y_i\to X)_{i\in I}$ of pairs of morphisms in $\Q$,
\[\left.\begin{array}{r}
1_X\leq \bigvee_i g_if_i\\
\forall i,j: f_ig_jf_j\leq f_i \\
\forall i,j: g_if_ig_j\leq g_j \\
\forall i,j: f_i\o f_ig_j\leq f_j\o \\
\forall i,j: f_ig_jg_j\o\leq g_i\o
\end{array}\right\}\Longrightarrow \forall i: f_i=g_i\o.\]
\end{enumerate}
We shall then say that $\Q$ is \emph{weakly Cauchy-bilateral\footnote{The term was chosen for no better reason than that this condition is strictly weaker than a similar condition that was named \emph{Cauchy-bilateral} in \cite{HS11}, as we shall see in \zcref{S5}.}}.
\end{theorem}
\begin{proof}
The equivalence (1$\Leftrightarrow$2) is quoted from \zcref{P1}, and (2$\Leftrightarrow$3) is the combined content of \zcref{L1} and \zcref{P2}(2$\Leftrightarrow$3) applied to the left adjoint distributor $\phi\:\1_X\dist\bbA$ viewed as a left adjoint bimodule $\phi\:((\1_X)_0,1_X)\dist(\bbA_0,\bbA)$. The equivalence (3$\Leftrightarrow$4) is really just an explicit reformulation of matrices in terms of their elements. Given matrices $M\:\{x\}\mat A$ and $N\:A\mat \{x\}$, one puts $X=tx$, $I=A$ and $Y_i=ti$, $f_i=M(i,x)$ and $g_i=N(x,i)$; and conversely, given a family $(f_i\:X\to Y_i,g_i\:Y_i\to X)_{i\in I}$, one puts $A=I$ with $ti=Y_i$, and $\{X\}$ with $tX=X$, and $M(i,x)=f_i$ and $N(x,i)=g_i$. Under this correspondence, the conditions expressed in (3) and (4) are straightforwardly equivalent.
\end{proof}
Whenever an involutive quantaloid $\Q$ is \emph{not} weakly Cauchy-bilateral, we can actually compute a symmetric $\Q$-category whose Cauchy completion is no longer symmetric. Indeed, suppose that there is a family $(f_i\:X\to Y_i,g_i\:Y_i\to X)_{i\in I}$ of pairs of morphisms in $\Q$ for which the five hypotheses in \zcref{P3}(4) hold, but not its conclusion. Define then the singleton $\Q$-set $\{*\}_X$ with type $t*=X$, the $\Q$-set $I$ with types $ti=Y_i$, and the matrices $M\:\{*\}_X\mat I$ and $N\:I\mat\{*\}_X$ with elements $M(i,*)=f_i$ and $N(*,i)=g_i$. It follows that the \emph{universal symmetric $\Q$-category} (i.e. the universal symmetric monad in $\Matr(\Q)$) determined by these matrices, 
\[\bbA=(M\swarrow M)\wedge(N\searrow N)\wedge(M\swarrow M)\o\wedge(N\searrow N)\o,\]
is a symmetric $\Q$-category on which $M\:\1_X\dist\bbA$ is a non-symmetric Cauchy presheaf, its right adjoint being $N\neq M\o$. See \zcref{S:Ex} for concrete (counter)examples.

A slight variant of \zcref{P3} is contained in Section 6 of the preprint \cite{GGH25} by J.\  Gutiérrez García and U.\ Höhle. Up to notation, their statement is precisely this:
\begin{theorem}[Gutiérrez García and Höhle, 2025]\label{TGGH}
Let $\Q$ be an involutive quantaloid. The following are equivalent:
\begin{enumerate}
\item Cauchy completion preserves the symmetry of $\Q$-categories,
\item for every family $(f_i\:X\to Y_i,g_i\:Y_i\to X)_{i\in I}$ of pairs of morphisms in $\Q$ satisfying the properties
\begin{enumerate}
\item $1_X\leq\bigvee g_if_i$,
\item for all $i,j\in I$: 
$g_if_ig_j\leq g_j$ and $f_ig_jf_j\leq f_i$ and $f_i\o f_ig_j\leq f_j\o$ and $f_i g_j g_j\o\leq g_i\o$,
\end{enumerate}
the following hold: $1_X\leq\bigvee_i g_i g_i\o$ and $1_X\leq \bigvee_i f_i\o f_i$.
\end{enumerate}
\end{theorem}
Clearly, Gutiérrez García and Höhle's \zcref{TGGH} has the same content as \zcref{P3}, except that the conclusion in the second statement is not \textit{exactly} the same as the conclusion in the fourth statement of \zcref{P3}. However, this is easily seen to be only a superficial difference: if we conclude $f_i=g_i\o$ (as in our \zcref{P3}(4)) then the hypothesis $1_X\leq\bigvee g_if_i$ implies both the conclusions $1_X\leq\bigvee_i g_ig_i\o$ and $1_X\leq\bigvee_i f_i\o f_i$ of Gutiérrez García and Höhle; and conversely, if we conclude $1_X\leq\bigvee_i g_ig_i\o$ and $1_X\leq\bigvee_i f_i\o f_i$ (as do Gutiérrez García and Höhle) then from the hypotheses $f_i\o f_ig_j\leq f_j\o$ and $f_i g_j g_j\o\leq g_i\o$ we can compute that $f_j=f_j1_X\leq f_j(\bigvee g_ig_i\o)=\bigvee_i(f_jg_ig_i\o)\leq g_j\o$ and similarly $g_j=1_Xg_j\leq(\bigvee_if_i\o f_i)g_j=\bigvee_i(f_i\o f_ig_j)\leq f_j\o$, so that indeed $f_j\o=g_j$ (as in the conclusion of \zcref{P3}(4)). So both results are completely equivalent---but our proof relies on the analysis of left adjoint bimodules between monads in $\Q$, and especially the notion of \emph{universal symmetric monad}, which we then apply to $\Q$-matrices, whereas Gutiérrez García and Höhle give a direct proof by a single (clever) computation through the construction of a suitable symmetric $\Q$-category equipped with a suitable Cauchy presheaf (which turns out to be exactly the computation of a \emph{universal symmetric monad} for given matrices).

\section{Relation with Cauchy-bilateral quantaloids}\label{S5}

The question of when the Cauchy completion of a symmetric $\Q$-category is again symmetric, was also addressed in \cite{HS11}. Here is a result from that paper which is relevant for us here\footnote{There is much more to \cite{HS11} than what is in this quote; see \zcref{S6}.}:
\begin{theorem}[Heymans and Stubbe, 2011]\label{T2}
Let $\Q$ be any small involutive quantaloid. If for each family $(f_i\:X\to Y_i, g_i\:Y_i\to X)_{i\in I}$ of pairs of morphisms in $\Q$,
$$\left.\begin{array}{c}
1_X\leq\bigvee_{i\in I}g_i f_i\\
\forall j,k\in I:\ f_k g_j f_j\leq f_k \\
\forall j,k\in I:\ g_j f_j g_k\leq g_k 
\end{array}\right\}\Longrightarrow\
1_X\leq\bigvee_{i\in I}(g_i\wedge f_i\o)(g_i\o\wedge f_i)$$
holds (in which case $\Q$ is said to be \emph{Cauchy-bilateral}), then the Cauchy completion of any symmetric $\Q$-category is symmetric.
\end{theorem}
This Theorem of Heymans and Stubbe gives a \emph{sufficient} condition for the Cauchy completion of any symmetric $\Q$-category to be symmetric, so it must be stronger than the \emph{necessary-and-sufficient} condition in \zcref{P3} (and the equivalent \zcref{TGGH} of Gutiérrez García and Höhle). (Actually, it is strictly stronger; see the examples in \zcref{S:Ex}.) But, to be fair, the philosophy behind \cite{HS11}, leading to \zcref{T2}, is different from the philosophy leading us here to \zcref{P3}. Below we give some elements of comparison.

Any bimodule $f\:(A,m)\dist(B,n)$ in $\Bim(\Q)$ determines a bimodule $f\:(A,m_s)\dist(B,n_s)$ in $\Bim\sym(\Q)$ (with the same underlying $\Q$-morphism) between the ``symmetrized'' monads $m_s=m\wedge m\o$ and $n_s=n\wedge n\o$ (simply because $fm\leq f$ and $nf\leq f$ evidently imply that $fm_s\leq f$ and $n_sf\leq f$ too). But whereas an adjoint pair in $\Bim(\Q)$, say
\[\begin{tikzcd}
(A,m)\ar[r,"f","\circ" marking,yshift=1ex]\ar[r,phantom,labels={font=\tiny},"\perp"] & (B,n)\ar[l,"g","\circ" marking,yshift=-1ex]
\end{tikzcd}\]
does indeed produce a pair of bimodules in $\Bim\sym(\Q)$,
\[\begin{tikzcd}
(A,m_s)\ar[r,"f","\circ" marking,yshift=1ex]\ & (B,n_s)\ar[l,"g","\circ" marking,yshift=-1ex]
\end{tikzcd}\]
this need not be an adjunction (we do have $m_s\leq gf$ but $fg\leq n_s$ need not hold), and even less so a symmetric one. But this latter pair itself can be ``symmetrized'', by computing
\[\begin{tikzcd}
(A,m_s)\ar[r,"{f\wedge g\o}","\circ" marking,yshift=1ex]\ & (B,n_s)\ar[l,"{f\o\wedge g}","\circ" marking,yshift=-1ex]
\end{tikzcd}\]
and then the counit $(f\wedge g\o)(f\o\wedge g)\leq n_s$ does hold, but the unit $m_s\leq (f\o\wedge g)(f\wedge g\o)$ no longer needs to hold. So, we wish to express a condition on $\Q$ under which the latter pair forms indeed a (symmetric) adjunction.
\begin{proposition}\label{L20}
Let $\Q$ be an involutive quantaloid. For any two objects $A$ and $B$ of $\Q$, the following conditions are equivalent:
\begin{enumerate}
\item any left adjoint $f\:(A,m)\dist(B,n)$ in $\Bim(\Q)$ (with right adjoint $f^*$) determines a symmetric left adjoint $f_s\:(A,m_s)\dist(B,n_s)$ in $\Bim\sym(\Q)$ by $f_s=f\wedge (f^*)\o$,
\item any universal left adjoint $f\:(A,1_A)\dist(B,t_f)$ (with right adjoint $f^*$) in $\Bim(\Q)$ determines a symmetric left adjoint $f_s\:(A,1_A)\dist(B,s_f)$ in $\Bim\sym(\Q)$ by $f_s=f\wedge (f^*)\o$,
\item for all morphisms $f\:A\to B$ and $g\:B\to A$ in $\Q$,
$$\left.\begin{array}{c}
1_A\leq gf\\
fgf\leq f\\
gfg\leq g
\end{array}\right\}\Longrightarrow\
1_A\leq(g\wedge f\o)(g\o\wedge f)$$
\end{enumerate}
If these conditions hold, then for every symmetric monad $n$ on $B$, every left adjoint $f\:(A,m)\dist(B,n)$ is symmetric.
\end{proposition}
\begin{proof}
(1$\Rightarrow$2) holds because $(1_A)_s=1_A$ and $(t_f)_s=s_f$. 

(2$\Rightarrow$1) For an adjunction $f\dashv f^*\:(A,m)\adjdist(B,n)$ in $\Bim(\Q)$, the bimodule $f_s\:(A,m_s)\dist(B,n_s)$ in $\Bim\sym(\Q)$ and its involute $f_s\o\:(B,n_s)\dist(A,m_s)$ always (exist and) satisfy the counit inequality $f_sf_s\o\leq n_s$; so we need only check the unit inequality $m_s\leq f_s\o f_s$. But by \zcref{L1}, the given adjunction also determines the universal adjunction $f\dashv f^*\:(A,1_A)\adjdist(B,t_f)$ (the same underlying morphisms but considered between different monads). By hypothesis (2), and because $(1_A)_s=1_A$ and $(t_f)_s=s_f$, this produces the symmetric adjunction $f_s\dashv f_s\o\:(A,1_A)\adjdist(B,s_f)$ (again, the same underlying morphisms but considered between different monads). By \zcref{L-10} then also $f_s\dashv f_s\o\:(A,m_s)\adjdist(B,s_f)$ is a symmetric adjunction, which produces the sought-after inequality $m_s\leq f_s\o f_s$, so that finally $f_s\dashv f_s\o\:(A,m_s)\adjdist(B,n_s)$ is indeed a symmetric adjunction.

(3) is the explicit statement of (2) with the notation $g=f^*$.

For the last claim, to avoid a calculation with the elementary conditions in \zcref{P2}(3) and statement (3) above (which is easy enough), we give a conceptual reason. By \zcref{L1} we need only check that all universal left adjoints, say $f\:(A,1_A)\dist(B,s_f)$, are symmetric. But the hypothesis in (1) here implies that $f_s=f\wedge(f^*)\o\:(A,1_A)\dist(B,s_f)$ is a symmetric left adjoint. The obvious inequality $f_s\leq f$ implies (by $f\dashv f^*$ and $f_s\dashv f_s\o$) that $f^*\leq f_s\o\leq f\o$; and similarly from $f_s\o\leq f^*$ we get $f\leq (f^*)\o$. So indeed $f^*=f\o$ in the first place.
\end{proof}
Letting $A$ and $B$ vary over all objects in $\Q$, we get:
\begin{theorem}\label{T10}
Let $\Q$ be an involutive quantaloid. The following conditions are equivalent:
\begin{enumerate}
\item any left adjoint $f\:(A,m)\dist(B,n)$ in $\Bim(\Q)$ determines a symmetric left adjoint\\ $f_s\:(A,m_s)\dist(B,n_s)$ in $\Bim\sym(\Q)$ by $f_s=f\wedge (f^*)\o$,
\item for all morphisms $f\:A\to B$ and $g\:B\to A$ in $\Q$,
$$\left.\begin{array}{c}
1_A\leq gf\\
fgf\leq f\\
gfg\leq g
\end{array}\right\}\Longrightarrow\
1_A\leq(g\wedge f\o)(g\o\wedge f)$$
\end{enumerate}
In this case, all adjunctions in $\Bim\sym(\Q)$ are symmetric.
\end{theorem}

Finally, we apply these results to $\Matr(\Q)$, with similar computations and simplifications as in the proof of \zcref{P3}, to find precisely Heymans and Stubbe's \zcref{T2}. We begin with an auxiliary result that we alluded to before \zcref{L0}.
\begin{lemma}\label{L-4}
Let $\Q$ be a small quantaloid. For a distributor $\Phi\:\bbA\dist\bbB$, the following are equivalent:
\begin{enumerate}
\item $\Phi\:\bbA\dist\bbB$ is a left adjoint,
%\item $\Phi\:\bbA_0\dist\bbB$ is a left adjoint on the discrete $\Q$-category $\bbA_0$,
\item for all $a\in\bbA_0$, $\Phi(-,a)\:\1_{ta}\dist \bbB$ is a left adjoint.
\end{enumerate}
In this case, the right adjoint to $\Phi$ is $\Psi\:\bbB\dist\bbA$ if and only if the right adjoint to each $\Phi(-,a)$ is $\Psi(a,-)\:\bbB\dist\1_{ta}$.
\end{lemma}
\begin{proof}
By \zcref{L-10}, the bimodule $\Phi\:\bbA\dist\bbB$ in $\Matr(\Q)$ is left adjoint if and only if, for the discrete $\Q$-category structure on $\bbA_0$, the bimodule $\Phi\:\bbA_0\dist\bbB$ is left adjoint. Now the $\Q$-set $\bbA_0$ is the direct sum of its singletons $\{*\}_{ta}$ (one for each $a\in\bbA_0$) in $\Matr(\Q)$, and the full embedding into $\Dist(\Q)$ preserves direct sums (since they are absolute (co)limits), so that the discrete category $\bbA_0$ is the direct sum of the singleton $\Q$-categories $\1_{ta}$ (one for each $a\in \bbA_0$) in $\Dist(\Q)$. For general reasons\footnote{A direct sum $A=\oplus_{i\in I}A_i$ in a quantaloid is given by a diagram $(s_i\dashv p_i\:A_i\adjar A)_{i\in I}$ satisfying $p_js_i=\delta_{ij}$ and $\bigvee_is_ip_i=1_A$. This presentation implies that it is an absolute (co)limit: every quantaloid homomorphism preserves these equations. It is then an easy and well-known fact that a morphism $f\:A\to B$ is a left adjoint if and only if each composite $fs_i\:A_i\to B$ is a left adjoint; and in this case, the right adjoint to $f$ is $g\:B\to A$ if and only if the right adjoint to each $fs_i$ is $p_ig\:B\to A_i$.},
the result follows.
\end{proof}
(We used \zcref{L-10} to prove \zcref{L-4}, but the latter also implies the former by considering one-object $\Q$-categories, i.e.\ monads in $\Q$. Similarly, considering discrete $\Q$-categories, the above gives a result on $\Q$-matrices; we shall not dwell on this, for it has no direct use here.)
\begin{theorem}\label{T30}
Let $\Q$ be a small involutive quantaloid. The following conditions are equivalent:
\begin{enumerate}
\item any left adjoint $\Phi\:\bbX\dist\bbA$ in $\Dist(\Q)$ determines a symmetric left adjoint $\Phi_s\:\bbX_s\dist\bbA_s$ in $\Dist\sym(\Q)$ by $\Phi_s=\Phi\wedge(\Phi^*)\o$,
\item any Cauchy presheaf $\phi\:\1_X\dist\bbA$ determines a symmetric Cauchy presheaf $\phi_s\:\1_X\dist\bbA_s$ by $\phi_s=\phi\wedge(\phi^*)\o$,
\item for any singleton $\Q$-set $\{x\}$, any $\Q$-set $A$, and any $\Q$-matrices $M\:\{x\}\mat A$ and $N\:A\mat\{x\}$, 
\[\left.\begin{array}{l}
1_{tx}\leq NM \\
MNM\leq M \\
NMN\leq N
\end{array}\right\}\Longrightarrow 1_{tx}\leq(M\o\wedge N)(M\wedge N\o),\]
\item for each family $(f_i\:X\to Y_i, g_i\:Y_i\to X)_{i\in I}$ of pairs of morphisms in $\Q$,
\[\left.\begin{array}{c}
1_X\leq\bigvee_{i\in I}g_i f_i\\
\forall j,k\in I:\ f_k g_j f_j\leq f_k \\
\forall j,k\in I:\ g_j f_j g_k\leq g_k 
\end{array}\right\}\Longrightarrow\
1_X\leq\bigvee_{i\in I}(g_i\wedge f_i\o)(g_i\o\wedge f_i).\]
\end{enumerate}
In this case, all adjunctions in $\Dist\sym(\Q)$ are symmetric.
\end{theorem}
\begin{proof}
(1$\Rightarrow$2) is trivial. 

(2$\Rightarrow$1) We apply \zcref{L-4} twice in the following. Given the adjunction $\Phi\dashv \Phi^*\:\bbX\adjdist\bbA$, we wish to show that $\Phi_s\:=\Phi\wedge(\Phi^*)\o\:\bbX_s\dist\bbA_s$ is left adjoint to its involute $\Phi\s\o$. But $\Phi\dashv\Phi^*$ also determines, for each $x\in\bbX_0$, a Cauchy presheaf $\Phi(-,x)\:\1_{tx}\dist\bbA$ with right adjoint $\Phi^*(x,-)\:\bbA\dist\1_{tx}$; by hypothesis (2), each of these determines a symmetric Cauchy presheaf
\[\Phi(-,x)_s=\Phi(-,x)\wedge(\Phi^*(x,-))\o=\Phi(-,x)\wedge(\Phi^*)\o(-,x)=(\Phi\wedge(\Phi^*)\o)(-,x)=\Phi_s(-,x)\] 
with right adjoint $(\Phi(-,x)_s)\o=\Phi_s\o(x,-)$; and in turn these ``pointwise'' adjoints assemble into the wanted adjunction $\Phi_s\dashv\Phi_s\o\:\bbX_s\adjdist\bbA_s$.

(2$\Leftrightarrow $3) is \zcref{L20}(1$\Leftrightarrow $3) applied to $\Matr(\Q)$. 

(3$\Leftrightarrow$4) is obtained by ``writing out'' the matrix-condition in terms of its elements, and vice versa (much like we did for \zcref{P3}(3$\Leftrightarrow$4) too).
\end{proof}

\section{Relation with distributive law}\label{S6}

Also in this section we shall suppose that $\Q$ is a small quantaloid. Up to now, we have worked exclusively with $\Q$-enriched categories and distributors; we shall now introduce functors too. 

A functor $F\:\bbA\to\bbB$ between two $\Q$-categories is a type-preserving object-function $F\:\bbA_0\to\bbB_0$ such that $\bbA(b,a)\leq\bbB(Fb,Fa)$ for all $a,b\in\bbA_0$. Functors compose (by composing the underlying object-functions), and for the obvious identities this makes for a category $\Cat(\Q)$. Every functor \emph{represents} an adjoint pair of distributors, 
\[\begin{tikzcd}
\bbA\ar[r,"{\bbB(-,F-)}","\circ" marking,yshift=1ex]\ar[r,phantom,labels={font=\tiny},"\perp"] & \bbB\ar[l,"{\bbB(F-,-)}","\circ" marking,yshift=-1ex]
\end{tikzcd}\]
This provides for a functorial inclusion
\[\Cat(\Q)\to\Dist(\Q)\:\Big(F\:\bbA\to\bbB\Big)\mapsto\Big(\bbB(-,F-)\:\bbA\dist\bbB\Big)\]
of the category $\Cat(\Q)$ into the quantaloid $\Dist(\Q)$; thus we can put 2-structure on $\Cat(\Q)$ by defining for $F\:\bbA\to\bbB$ and $G\:\bbA\to\bbB$,
\[F\leq G\stackrel{\text{def}}{\Longleftrightarrow}\bbB(-,F-)\leq\bbB(-,G-)\Longleftrightarrow\bbA\leq\bbB(F-,G-)\Longleftrightarrow\forall a\in\bbA_0:1_{ta}\leq\bbB(Fa,Ga)\]
which then makes the above inclusion a 2-functor. (It is the proarrow equipment where $\Q$-enriched category theory is done.)

The full coreflective subcategory $\Cat\sym(\Q)\hookrightarrow\Cat(\Q)$ of symmetric $\Q$-categories is comonadic: the symmetrization comonad $(-)_s\:\Cat(\Q)\to\Cat(\Q)$ sends a $\Q$-category $\bbA$ to $\bbA_s=\bbA\wedge\bbA\o$, and a functor $F\:\bbA\to\bbB$ to the functor $F\s\:\bbA\s\to\bbB\s\:a\mapsto Fa$ (with the same object-function). The counit for this comonad is the inclusion $S_\bbA\:\bbA\s\to\bbA\:a\mapsto a$ and the comultiplication $\bbA\s\to(\bbA\s)\s$ is trivial.

On the other hand, a $\Q$-category $\bbA$ is said to be \emph{Cauchy-complete} when every Cauchy presheaf $\phi\:\1_X\dist\bbA$ is representable: there exists an object $a\in\bbA$ such that $\phi=\bbA(-,a)$. (There are many equivalent formulations of this important concept; see \cite{S05}, where several historical references are given.) The full reflective subcategory $\Cat\cc(\Q)\hookrightarrow\Cat(\Q)$ of Cauchy-complete $\Q$-categories is monadic\footnote{Strictly speaking, the algebras for the Cauchy completion monad are the \emph{skeletal} Cauchy-complete $\Q$-categories, and any Cauchy-complete category is equivalent (not necessarily isomorphic) to a skeletal one.}: the Cauchy completion monad $(-)\cc\:\Cat(\Q)\to\Cat(\Q)$ sends a $\Q$-category $\bbA$ to the category $\bbA\cc$ defined in \zcref{S1} (so its objects are Cauchy presheaves into $\bbA$), and a functor $F\:\bbA\to\bbB$ is sent to the functor $F\cc\:\bbA\cc\to\bbB\cc$ that sends a Cauchy presheaf $\phi\:\1_X\dist\bbA$ to the Cauchy presheaf $\bbB(-,F-)\circ\phi\:\1_X\dist\bbB$. The unit for this monad is the inclusion $\bbA\to\bbA\cc$ sending an object $a\in\bbA_0$ to the representable Cauchy presheaf $\bbA(-,a)\:\1_{ta}\dist\bbA$, and the multiplication $(\bbA\cc)\cc\to\bbA\cc$ is an isomorphism (it is left adjoint to the unit on $\bbA\cc$, i.e.\ the monad is in fact a KZ-doctrine).

The two all-important notions from the previous sections -- symmetry and adjoint distributors -- are now available in a different packaging: as the comonad
\[(-)\s\:\Cat(\Q)\to\Cat(\Q)\mbox{ with category of coalgebras }\Cat\sym(\Q)\]
and the monad
\[(-)\cc\:\Cat(\Q)\to\Cat(\Q)\mbox{ with category of algebras }\Cat\cc(\Q).\]
The following conclusion is then a rearrangement\footnote{All the ``ingredients'' are present in \cite{HS11}, and its authors explicitly show that Cauchy-bilaterality implies the existence of a distributive law \emph{with invertible components}; however, they did not value the mere \emph{existence} of that distributive law, and thus missed the opportunity to catch what is here called weak Cauchy-bilaterality. We believe that the second named author of \cite{HS11} is to blame.} of results that appear in \cite{HS11}: 
\begin{theorem}\label{TX}
A small involutive quantaloid $\Q$ is:
\begin{enumerate}
\item weakly Cauchy-bilateral if and only if there is a (necessarily unique) distributive law of Cauchy completion over symmetrization,
$$\xymatrix@R=3ex@C=1ex{
 & \Cat(\Q)\ar[dl]_{(-)\s}\ar[dr]^{(-)\cc} \\
\Cat(\Q)\ar[dr]_{(-)\cc} & \stackrel{\lambda}{\Longrightarrow} & \Cat(\Q)\ar[dl]^{(-)\s} \\
 & \Cat(\Q)}$$
\item Cauchy-bilateral if and only if that distributive law exists and is a natural isomorphism.
\end{enumerate}
\end{theorem}
\begin{proof}
(1) We have shown that $\Q$ is weakly Cauchy-bilateral if and only if the Cauchy completion of a symmetric $\Q$-category is symmetric. This literally means that the monad $(-)\cc\:\Cat(\Q)\to\Cat(\Q)$ restricts to the full subcategory $\Cat\sym(\Q)\hookrightarrow\Cat(\Q)$ and makes this diagram commute:
$$\xymatrix@=8ex{
\Cat(\Q)\ar[r]^{(-)\cc} & \Cat(\Q) \\
\Cat\sym(\Q)\ar@{-->}[r]_{(-)\cc}\ar[u]^{\mathrm{incl.}} & \Cat\sym(\Q)\ar[u]_{\mathrm{incl.}}}$$
In turn, by Power and Watanabe's \cite[Theorems 3.10 and 5.10, Definition 6.1]{PW02}, this is equivalent to saying that there is a distributive law $\lambda\:(-)\cc\circ(-)\s\tto(-)\s\circ(-)\cc$. The unicity of $\lambda$ is a consequence of the categories of (co)algebras being (co)reflective.

(2) Now suppose that (1) holds. The (unique) distributive law $\lambda\:(-)\cc\circ(-)_s\tto(-)_s\circ(-)\cc$ can be computed\footnote{Recall from \cite{PW02} that, for a monad $(T,\mu,\eta)$ and a comonad $(D,\delta,\varepsilon)$ on a category $\C$, a distributive law $\lambda\:TD\tto DT$ is a natural transformation satisfying certain compatibility conditions with the (co)units and (co)multiplications. When the categories of (co)algebras are (co)reflective (i.e.\ $T$ and $D$ are idempotent), there is at most one distributive law; it exists if and only if each $TDA$ is a $D$-coalgebra (i.e.\ $\varepsilon_{TDA}$ is invertible), and then its components are $\lambda_A=DT(\varepsilon_A)\circ\varepsilon_{TDA}\inv\:TDA\to DTDA\to DTA$. In our case $\C=\Cat(\Q)$, $T=(-)\cc$ and $D=(-)\s$, with $\varepsilon_\bbA=S_\bbA$, which is invertible if and only if $\bbA$ is symmetric.} with the (co)units and (co)multiplications of the comonad $(-)\s$ and the monad $(-)\cc$, namely, its component at a $\Q$-category $\bbA$ is
\[\lambda_{\bbA}\:(\bbA\s)\cc\to(\bbA\cc)\s\:\Big(\phi\:\1_X\dist\bbA\s\Big)\mapsto\Big(\bbA(-,S_\bbA-)\circ\phi\:\1_X\dist\bbA\Big).\]
(That is to say, a Cauchy presheaf $\phi\:\1_X\dist\bbA\s$ gets composed with the left adjoint distributor $\bbA(-,S_\bbA-)\:\bbA_s\dist\bbA$ determined by the counit $S_\bbA\:\bbA\s\to\bbA$ of the symmetrization.) Because $\Q$ is weakly Cauchy-bilateral, we already know that the objects of $(\bbA\s)\cc$ are symmetric Cauchy presheaves; that is, $(\bbA\s)\cc$ coincides with what was written as $(\bbA\s)\sc$, and called the \emph{symmetric completion} of $\bbA$, in \cite[Proposition 3.3]{HS11}. Therefore, the component $\lambda_\bbA\:(\bbA\s)\cc\to(\bbA\cc)\s$ is identical to the functor $L_\bbA\:(\bbA\s)\sc\to(\bbA\cc)\s$ that appears in \cite[Propositions 3.4 and 3.6]{HS11}. Finally, in \cite[Theorem 3.7]{HS11} it is shown that $L_\bbA$ is an isomorphism for all $\bbA$ if and only if  $\Q$ is Cauchy-bilateral.
\end{proof}

\section{Examples and summary}\label{S:Ex}

Let us begin with the ``original counter-example'' of \cite{BW82}, rephrased slightly:
\begin{example}[Betti and Walters, 1982]\label{E3}
Let $Q$ be the free quantale\footnote{The free quantaloid $\Q$ on a given category $\C$ has the same objects as $\C$, its hom-sup-lattices are powerset, $\Q(X,Y)=\P(\C(X,Y))$, and the composite of $S\subseteq\Q(X,Y)$ with $T\subseteq\Q(Y,Z)$ is $S\cdot T=\{s\cdot t\mid s\in S,t\in T\}$. When $\C$ is a groupoid, then $\Q$ carries the \emph{canonical involution} given by $T\mapsto T\o=\{t\inv\mid t\in T\}$. This can be applied to monoids and groups; for a commutative group, the free quantale is also commutative, and can thus also be considered with the \emph{identity involution}.} on the group $\Z_3=\{\bar{0},\bar{1},\bar{2}\}$: it is commutative, so we can equip it with the identity involution (which is different from the canonical involution). The adjoint pair $\{\bar{1}\}\dashv\{\bar{2}\}$ in $Q$ is not symmetric, so (from the necessary condition in \zcref{C0}) not all adjunctions in $\Dist\sym(Q)$ are symmetric, and thus $Q$ is not weakly Cauchy-bilateral.
\end{example}

To quote the next batch of examples from \cite{HS11}, we first recall from \textit{op.cit.}\ that a quantaloid $\Q$ is \emph{strongly Cauchy-bilateral} if for each family $(f_i\:X\to Y_i, g_i\:Y_i\to X)_{i\in I}$ of pairs of morphisms in $\Q$,
\[1_X\leq\bigvee_{i\in I}g_i f_i\quad\Longrightarrow\quad 1_X\leq\bigvee_{i\in I}(g_i\wedge f_i\o)(g_i\o\wedge f_i)\]
Strongly Cauchy-bilateral implies Cauchy-bilateral, and the two are equivalent whenever $\Q$ is integral (i.e.\ each identity morphism $1_A$ is the top element of $\Q(A,A)$). 
\begin{example}[Heymans and Stubbe, 2011]\label{E1}
\begin{enumerate}[wide,label=(\alph*),nosep]
\item There is a quantale with sup-lattice given by the Hasse diagram
$$\xymatrix@R=0ex@C=1.5ex{
 & \top & \\
1\ar@{-}[ur] \\
 & & a\ar@{-}[uul] \\
b\ar@{-}[uu] \\
 & 0\ar@{-}[ul]\ar@{-}[uur]}$$ 
and the commutative multiplication with $1$ as unit element, $0$ as absorbing element, and furthermore defined by $a\top=\top$, $aa=b$ and $ab=a$ (and so $bb=b$ and $b\top=\top$ too); it is Cauchy-bilateral for the identity involution, but not strongly so.
\item Any locale $L$ is strongly Cauchy-bilateral (for the identity involution); and so is the quantaloid $L\si$ obtained by splitting idempotents in $L$ (for the identity involution). This means that all adjoints in $\Dist\sym(L\si)$ are symmetric, or -- equivalently -- that the Cauchy completion of a symmetric $L\si$-category is again symmetric. This is important in the work of Walters \cite{W81}: the Cauchy-complete symmetric $L\si$-categories are exactly sheaves on $L$; put differently, the category $\Map(\Dist\sym(L\si))$ is the topos of sheaves on $L$.
\item Any locally localic and modular\footnote{A quantaloid $\Q$ is locally localic when each $\Q(X,Y)$ is a locale; and $\Q$ is modular if it is involutive and when for any morphisms $f\:Z\to Y$, $g\:Y\to X$ and $h\:Z\to X$ in $\Q$ we have $gf\wedge h\leq g(f\wedge g\o h)$; see \cite{FS90}.} quantaloid $\Q$ is strongly Cauchy-bilateral, as shown in \cite[Example 4.9]{HS11}. This includes (i) locales and their split-idempotent completions; (ii) so-called \emph{small quantaloids of closed cribles}, see \cite{HS12,W82}; (iii) the quantaloid $\Rel(\mathcal{E})$ of relations in a topos $\mathcal{E}$, with the usual involution; (iv) the free quantaloid on a groupoid, with its canonical involution. Any full subquantaloid of a locally localic and modular quantaloid is itself locally localic and modular; so e.g.\ the quantale $\Rel(X,X)$ of all relations on a set $X$ is locally localic and modular.
\item Lawvere's \cite{L73} quantale $([0,\infty]\op,+,0)$ is strongly Cauchy-bilateral (and so the Cauchy completion of a symmetric metric space is again symmetric). This quantale is localic but not modular, so locality plus modularity is strictly stronger than strongly Cauchy-bilateral.
\end{enumerate}
\end{example}

Next up is an easy example to underline the importance of the chosen involution.
\begin{example}[Four-element Boolean algebra]\label{E2}
We can view the four-element Boolean algebra $B_4=\{0,a,a',1\}$ as an (integral) quantale with meet as composition. It can then be equipped either with the identity involution or with the (``swap'') involution determined by $a\leftrightarrow a'$; let us write $(B_4,\id)$ and $(B_4,\sw)$ to clearly distinguish these two different involutive quantales. Then we have that the former is locally localic and modular (and thus also strongly Cauchy-bilateral, etc.)\ but $(B_4,\sw)$ is not even weakly Cauchy-bilateral: an easy computation shows that the condition in \zcref{P3}(4) fails for the family $(a,a),(a',a')$. In other words, the matrices 
\[M=\begin{pmatrix}a\\a'\end{pmatrix}\mbox{ and }N=\begin{pmatrix}a & a'\end{pmatrix}\]
have as their universal symmetric monad in $\Matr(B_4,\sw)$ (i.e.\ universal symmetric $(B_4,\sw)$-category)
\[\bbA=(M\swarrow M)\wedge(N\searrow N)\wedge(M\swarrow M)^\sw\wedge(N\searrow N)^\sw=\begin{pmatrix}
1 & 0 \\ 0 & 1
\end{pmatrix}\]
whose Cauchy completion is not symmetric, precisely because $M\dashv N$ is (by construction) a Cauchy presheaf on $\bbA$, yet $M^\sw\neq N$. To see that such a universal symmetric category need not be discrete, it suffices to consider the family $(a,1),(a',1)$ instead: the matrices, and the universal symmetric $(B_4,\sw)$-category they determine, now are
\[M'=\begin{pmatrix}a\\a'\end{pmatrix}\mbox{ and } N'=\begin{pmatrix}1 & 1\end{pmatrix}\mbox{ and  }\bbA'=\begin{pmatrix}
1 & a \\ a' & 1
\end{pmatrix}.\]
We note, by the way, that the only left adjoint in $B_4$, $1\dashv 1$, is symmetric for both involutions; this shows that \zcref{C0} gives only a \emph{necessary} condition.
\end{example}

Our final example shows that weak Cauchy-bilaterality is indeed strictly weaker than Cauchy-bilaterality. We used \emph{Anthropic's Claude Opus 5.5} to find this example: \emph{Claude} found the multiplication table by a computer search, verified the relevant axioms and conditions by an exhaustive computation, supplied the proof of weak Cauchy-bilaterality given below, and recognized the five-element Brandt semigroup in the table. Through a literature search, the (human) author then found the matrix presentation below, which considerably simplifies the example.
\begin{example}[Seven-element Brandt quantale]\label{E4}
The seven Boolean matrices
\[\top=\matr{1&1\\1&1}\quad 1=\matr{1&0\\0&1}\quad 0=\matr{0&0\\0&0}\]
\[x=\matr{0&1\\1&1}\quad p=\matr{1&0\\1&1}\quad q=\matr{1&1\\0&1}\quad y=\matr{1&1\\1&0}\]
are the elements of the sup-lattice for the elementwise order with Hasse diagram on the left, and fill the multiplication table (which omits the unit element $1$ and the absorbing element $0$) for the (Boolean) matrix multiplication on the right:
$$\begin{array}{c}
\xymatrix@R=2ex@C=0.5ex{
& & & \top\ar@{-}[dlll]\ar@{-}[dl]\ar@{-}[dr]\ar@{-}[drrr] & & & \\
x & & p & & q & & y \\
& & & 1\ar@{-}[ul]\ar@{-}[ur] & \\
& & & 0\ar@{-}[uulll]\ar@{-}[u]\ar@{-}[uurrr] & & & }
\end{array}
\hspace{2cm}
\begin{array}{c|ccccc}
 & x & y & p & q & \top\\ \hline
x & \top & p & \top & x & \top\\
y & q & \top & y & \top & \top \\
p & x & \top & p & \top & \top\\
q & \top & y & \top & q & \top \\
\top & \top & \top & \top & \top & \top 
\end{array}$$
Thus, these seven matrices form a subquantale $Q$ of the quantale of $2\times 2$ Boolean matrices (= relations on a 2-element set). Matrix transposition restricts to $Q$ (and interchanges $p$ and $q$ while fixing all other elements), so $Q$ is a (non-commutative, non-integral) involutive quantale\footnote{This quantale $Q$ is known in the semigroup literature as the \emph{additively idempotent semiring} $\Sigma_7$, see \cite{D09}. The multiplication table is known as the \emph{five-element Brandt semigroup} $B_2$, see \cite{L98}. Inverse semigroups and quantales are deeply connected, see \cite{R07}.}.

This involutive quantale $Q$ is not Cauchy-bilateral: the pair $(y,x)$ satisfies the hypotheses of the condition in \zcref{T2}, but not its conclusion. In terms of monads: the universal adjunction
\[\begin{tikzcd}
(1)\ar[r,"y","\circ" marking,yshift=1ex]\ar[r,phantom,labels={font=\tiny},"\perp"] & (q)\ar[l,"x","\circ" marking,yshift=-1ex]
\end{tikzcd}\]
(which is not symmetric, for $q\o\neq q$ and $y\o\neq x$) does \emph{not} determine a symmetric universal adjunction: the symmetrized monad $q_s=q\wedge q\o=q\wedge p=1$ and the symmetrized bimodules $y\wedge x\o=y\wedge x=0$ and $y\o\wedge x=y\wedge x=0$, 
\[\begin{tikzcd}
(1)\ar[r,"y\wedge x\o","\circ" marking,yshift=1ex] & (q_s)\ar[l,"y\o\wedge x","\circ" marking,yshift=-1ex]
\end{tikzcd}
=
\begin{tikzcd}
(1)\ar[r,"0","\circ" marking,yshift=1ex] & (1)\ar[l,"0","\circ" marking,yshift=-1ex]
\end{tikzcd}
\]
are clearly not adjoint. This shows that there is a universal adjunction in $\Bim(Q)$ that does not symmetrize to a universal symmetric adjunction in $\Bim\sym(Q)$. Identifying monads in $Q$ with one-object $Q$-categories, this produces also a counterexample in $\Dist(Q)$.

However, $Q$ is weakly Cauchy-bilateral. To check that it satisfies the condition in \zcref{P3}(4), we will use four easy facts: for all $u,v\in Q$,
\begin{enumerate}[label=(\alph*),nosep]
\item $uv\neq 0$ whenever $u\neq 0\neq v$,
\item $u\o u=uu\o=\top$ for every $u\notin\{0,1\}$;
\item $u\top=\top u=\top$ for every $u\neq 0$;
\item if $u\leq 1$ then $u\in\{0,1\}$.
\end{enumerate}
First let $(f,g)$ be a pair of non-zero elements satisfying $f\o fg\leq f\o$ and $fgg\o\leq g\o$ (two of the hypotheses in \zcref{P3}(4), taking $i=j$). If $f\neq 1$, then $\top=\top g=f\o fg\leq f\o$ by (b) and (c), so $f=\top$; and then $\top=\top gg\o=fgg\o\leq g\o$ by (a) and (c), so $g=\top$. If $f=1$, then $g=f\o fg\leq f\o=1$, so $g=1$ by (d). Hence, in a family $(f_i,g_i)_{i\in I}$ satisfying the hypotheses of \zcref{P3}(4), each pair is $(1,1)$ or $(\top,\top)$, or has $0$ as one of its components. Pairs of the latter kind contribute $0$ to $\bigvee_ig_if_i$, so the covering condition $1\leq\bigvee_ig_if_i$ forces some $(f_j,g_j)$ to be $(1,1)$ or $(\top,\top)$. We claim that then every pair $(f_i,g_i)$ with a component equal to $0$ is in fact $(0,0)$:
\begin{itemize}
\item if $(f_j,g_j)=(\top,\top)$ and $f_i\neq0=g_i$, then $\top=f_i\top\top=f_ig_jg_j\o\leq g_i\o=0$, a contradiction; and if $g_i\neq0=f_i$, then $\top=\top\top g_i=f_j\o f_jg_i\leq f_i\o=0$, again a contradiction;
\item if $(f_j,g_j)=(1,1)$ and $f_i\neq0=g_i$, then $f_i\o f_i=f_i\o f_ig_j\leq f_j\o=1$, so $f_i=1$ by (a), (b) and (d); but then $1=f_ig_jg_j\o\leq g_i\o=0$, a contradiction; and if $g_i\neq0=f_i$, then $g_ig_i\o=f_jg_ig_i\o\leq g_j\o=1$, so $g_i=1$; but then $1=f_j\o f_jg_i\leq f_i\o=0$, a contradiction.
\end{itemize}
Therefore every pair in the family is $(0,0)$, $(1,1)$ or $(\top,\top)$, and each of these satisfies $f_i=g_i\o$, as required.

Remark that $Q$ is an involutive subquantale of the quantale $\Rel(2,2)$ of relations on a two-element set (with usual involution). We saw in \zcref{E1} that the latter is locally localic and modular, so it is also (strongly) Cauchy-bilateral; but $Q$ is not even Cauchy-bilateral. So none of these properties is inherited by involutive subquantales.
\end{example}

To clearly articulate their relationship, let us summarize the different properties encountered in this paper as well as those quoted from \cite{HS11,FS90}. 
\begin{summary}
An involutive quantaloid $\Q$ is: 
\begin{enumerate}[label=\Alph*.]
\item \emph{locally localic and modular} \cite{FS90} if each hom-sup-lattice is a locale and for any three morphisms $f\:Z\to Y$, $g\:Y\to X$ and $h\:Z\to X$ in $\Q$ we have $gf\wedge h\leq g(f\wedge g\o h)$,
\item \emph{strongly Cauchy-bilateral} \cite{HS11} if for each family $(f_i\:X\to Y_i, g_i\:Y_i\to X)_{i\in I}$ of pairs of morphisms in $\Q$ we have
\[1_X\leq\bigvee_{i\in I}g_i f_i\quad\Longrightarrow\quad 1_X\leq\bigvee_{i\in I}(g_i\wedge f_i\o)(g_i\o\wedge f_i)\]
\item \emph{Cauchy-bilateral} \cite{HS11} if for each family $(f_i\:X\to Y_i, g_i\:Y_i\to X)_{i\in I}$ of pairs of morphisms in $\Q$ we have
\[\left.\begin{array}{c}
1_X\leq\bigvee_{i\in I}g_i f_i\\
\forall j,k\in I:\ f_k g_j f_j\leq f_k \\
\forall j,k\in I:\ g_j f_j g_k\leq g_k 
\end{array}\right\}\Longrightarrow\
1_X\leq\bigvee_{i\in I}(g_i\wedge f_i\o)(g_i\o\wedge f_i).\]
\item \emph{weakly Cauchy-bilateral} if for any family $(f_i\:X\to Y_i,g_i\:Y_i\to X)_{i\in I}$ of pairs of morphisms in $\Q$ we have
\[\left.\begin{array}{r}
1_X\leq \bigvee_i g_if_i\\
\forall i,j: f_ig_jf_j\leq f_i \\
\forall i,j: g_if_ig_j\leq g_j \\
\forall i,j: f_i\o f_ig_j\leq f_j\o \\
\forall i,j: f_ig_jg_j\o\leq g_i\o
\end{array}\right\}\Longrightarrow \forall i: f_i=g_i\o.\]
\item \emph{map-symmetric} if all adjunctions in $\Q$ are symmetric.
\end{enumerate}
If $\Q$ is small, then 
\[\begin{array}{rcl}
C&\Longleftrightarrow&\text{all adjoints in $\Dist(\Q)$ determine symmetric adjoints in $\Dist\sym(\Q)$,}\\[1ex]
&\Longleftrightarrow&\text{there exists a distributive law $\lambda\:(-)\cc\circ(-)\s\tto(-)\s\circ(-)\cc$ on $\Cat(\Q)$}\\[1ex]
&&\text{whose components are invertible,}\\[2ex]
D&\Longleftrightarrow&\text{all adjoints in $\Dist\sym(\Q)$ are symmetric.}\\[1ex]
&\Longleftrightarrow&\text{the Cauchy completion of any symmetric $\Q$-category is symmetric,}\\[1ex]
&\Longleftrightarrow&\text{there exists a distributive law $\lambda\:(-)\cc\circ(-)\s\tto(-)\s\circ(-)\cc$ on $\Cat(\Q)$.}
\end{array}\]
We have the following \emph{strict} implications: $A\Longrightarrow B \Longrightarrow C \Longrightarrow D \Longrightarrow E$.
\end{summary}

\end{document}